\documentclass[11pt,reqno]{amsart}
\usepackage[T1]{fontenc}
\usepackage{lmodern,amssymb}
\usepackage[expansion=false]{microtype}
\usepackage[a4paper,hmargin=29mm,vmargin=25.4mm]{geometry}
\usepackage{needspace}
\usepackage[hidelinks]{hyperref}
\hypersetup{pdftitle={Ramification of period maps and slope defects of marked fibrations},
	pdfauthor={Kefeng Liu,Liangdi Zhang,and Shiming Zhang}}
\newtheorem{mainthm}{Theorem}

\newtheorem{theorem}{Theorem}[section]
\newtheorem{lemma}[theorem]{Lemma}
\newtheorem{corollary}[theorem]{Corollary}
\theoremstyle{remark}
\newtheorem{remark}[theorem]{Remark}
\newtheorem*{introremark}{Remark}
\newtheorem{example}[theorem]{Example}
\numberwithin{equation}{section}
\allowdisplaybreaks[1]
\title[Period maps and marked slope defects]{Ramification of period maps and slope defects of marked fibrations}
\author{Kefeng Liu}
\address{Mathematical Sciences Research Center, Chongqing University of Technology,
	Chongqing 400054, China}
\email{kefengliu@cqut.edu.cn}
\author{Liangdi Zhang}
\address{Mathematical Sciences Research Center, Chongqing University of Technology,
	Chongqing 400054, China}
\email{ldzhang91@163.com}
\author{Shiming Zhang}
\address{School of Mathematical Sciences, Chongqing Normal University, Chongqing 401331, China}
\email{1257136979@qq.com}
\makeatletter
\@ifundefined{subjclassname@2020}{%
	\@namedef{subjclassname@2020}{\textup{2020} Mathematics Subject Classification}%
}{}
\makeatother
\date{}
\begin{document}
	\setlength{\parskip}{2.5pt plus .5pt minus .4pt}
	
	\begin{abstract}
		For a polarized variation of Hodge structure of weight one over a
		curve, we express the Arakelov defect as a ramification term and a
		curvature integral. The integral vanishes precisely when the lifted
		period map takes values in a diagonal disk in Siegel space.
		For semistable families of curves, we compute the slope defect for
		differentials with prescribed poles along marked sections.
	\end{abstract}
	\maketitle
	
	\section{Introduction}
	
	For a semistable family of curves $f:X\to B$, the period map of the
	Jacobians and the evaluation of differentials give upper bounds on
	$\lambda=\deg f_*\omega_{X/B}$. We study the contributions of
	ramification and of the base locus to the respective defects.
	
	Let $B$ be a smooth connected projective complex curve, $A\subset B$
	a finite set and $U=B\setminus A$. Put
	$\Omega=\Omega_B^1(\log A)$ and $d_A=\deg\Omega=2g(B)-2+|A|$.
	Consider a polarized real variation of Hodge structure of weight one
	on $U$ with Hodge numbers $(g,g)$ and unipotent local monodromy.
	Let $E$ be the extension of the Hodge subbundle $F^1$ in Deligne's
	canonical extension of the flat bundle. Write $\lambda=\deg E$ and
	let $r$ be the generic rank of the symmetric logarithmic Higgs field
	$\theta:E\to E^\vee\otimes\Omega$.
	
	Assume the lifted period map $\Phi:\widetilde U\to\mathbb H_g$ is
	nonconstant. For the refinement $2\lambda\le r d_A$ of Faltings'
	inequality~\cite{Faltings}, see Green, Griffiths and Kerr~\cite[(I.6)]{GGK}.
	Their formula~\cite[(VI.A.10)]{GGK} expresses $r d_A-2\lambda$ in
	terms of $\deg\ker\theta$ and the determinant on $E/\ker\theta$.
	For the general Higgs bundle method, see Peters~\cite[\S\S2--3]{Peters}.
	
	This determinant can vanish even where $d\Phi\ne0$.
	To isolate ramification, let $R$ be the common zero divisor of the
	entries of $\theta$, computed in the frame $dz/z$ along $A$.
	On $U$ it is the zero divisor of $d\Phi$.
	Normalize the Siegel metric to have curvature $-1$ on a minimal disk.
	Let $\omega_\Phi$ be its pullback area form on $U$. On
	$U'=U\setminus\operatorname{supp}R$ write $K_\Phi$ for the induced
	Gaussian curvature and $H_\Phi$ for the ambient holomorphic sectional
	curvature along $d\Phi$. After moving the period point to $\sqrt{-1}\,I_g$
	by a real symplectic transformation, let $\sigma_1,\ldots,\sigma_r$
	be the $r$ largest singular values of $d\Phi(\partial_z)$, including
	zeros, and put $p_j=\sigma_j^2/\sum_k\sigma_k^2$.
	
	\begin{mainthm}\label{hg:main}
		Ramification contributes $r\deg R$ to $r d_A-2\lambda$.
		The remaining defect $D_H:=r(d_A-\deg R)-2\lambda$ satisfies
		\begin{equation}\label{hg:identity}
			\begin{aligned}
				D_H&=\frac{r}{2\pi}\int_{U'}\left(-K_\Phi-\frac1r\right)\omega_\Phi\\
				&=\frac1{2\pi}\int_{U'}\left\{
				r(H_\Phi-K_\Phi)+\sum_{j<k}(p_j-p_k)^2\right\}\omega_\Phi\ge0 .
			\end{aligned}
		\end{equation}
		Equality holds precisely when $\Phi$ takes values in a diagonal disk
		of rank $r$. Equivalently, in some real symplectic basis,
		$\Phi=\operatorname{diag}(hI_r,\sqrt{-1}\,I_{g-r})$ for a holomorphic
		$h:\widetilde U\to\mathbb H_1$.
	\end{mainthm}
	
	\begin{introremark}
		If $D_H=0$, the map $h$ may ramify or omit points. If
		$2\lambda=r d_A$, then $h$ is a biholomorphism
		(Corollary~\ref{hg:full}, see also~\cite{VZ}).
	\end{introremark}
	
	Let $f:X\to B$ be a relatively minimal semistable fibration of
	connected curves of genus $g\ge2$ with $X$ smooth and projective.
	Let $\Sigma$ be the set of points where the stable fibre is not of
	compact type. The relative Jacobian extends as an abelian scheme over
	$B\setminus\Sigma$~\cite[\S3]{LuZuo}, with Hodge bundle
	$E=f_*\omega_{X/B}$ on $B$.
	
	\begin{corollary}\label{join:disk}
		Suppose $f$ is nonisotrivial. For the Jacobians take $A=\Sigma$
		and define $r$ and $R$ as in Theorem~\ref{hg:main}. Then
		$2\lambda\le r(d_\Sigma-\deg R)$, with equality precisely when
		the lifted period map takes values in a diagonal disk of rank $r$.
		In this case the generalized Jacobian of each stable fibre over
		$\Sigma$ has toric rank $r$.
	\end{corollary}
	
	The same bundle $E$ enters the evaluation map $f^*E\to\omega_{X/B}$.
	Write $K_f=c_1(\omega_{X/B})$. The slope inequality of
	Cornalba--Harris~\cite{CH} and Xiao~\cite{Xiao} gives
	$gK_f^2\ge4(g-1)\lambda$.
	Moriwaki~\cite[Remark~3.10]{Moriwaki96} bounds the discriminant of
	the kernel by $gK_f^2-4(g-1)\lambda$. Barja and Stoppino~\cite[proof of Proposition~2.4]{BS}
	compute both base locus terms for general linear systems.
	
	We now allow poles along sections. To retain $\lambda$ in the
	formula, we compute how the degree of the direct image changes.
	Let $P=\sum_i a_iP_i$, where the $P_i$ are disjoint
	sections in the smooth locus of $f$ and the $a_i$ are positive
	integers. For $m=\sum_i a_i\ge2$ put $L=\omega_{X/B}(P)$. On a
	general fibre $F$ its degree is $d=2g-2+m$, and $f_*L$ has rank
	$n=g-1+m$. For $\psi_i=\deg P_i^*\omega_{X/B}$ set
	\[
	J(P)=K_f^2+\sum_i a_i\left(1+\frac{(g-1)(a_i-1)}{n}\right)\psi_i .
	\]
	Write $N$ for the kernel of $f^*f_*L\to L$ and $\mathcal I_ZL(-D)$
	for its image. Here $D$ is the vertical fixed divisor and $Z$ the
	residual base scheme of length $\ell(Z)$. For a vector bundle $W$
	of rank $q$ on $X$, write
	$\Delta(W)=\int_X(2q\,c_2(W)-(q-1)c_1(W)^2)$.
	
	\begin{mainthm}\label{sl:marked}
		The slope defect for $\omega_{X/B}(P)$ satisfies
		\begin{equation}\label{sl:weights}
			nJ(P)-2d\lambda
			=\Delta(N)+2(n-1)\ell(Z)+n(2L\cdot D-D^2).
		\end{equation}
		Each term on the right is nonnegative. Equality $nJ(P)=2d\lambda$
		holds precisely when evaluation is surjective and $\Delta(N)=0$.
		If $m>2$, then $N$ is stable for a suitable polarization on $X$ and
		$\Delta(N)$ is the energy of the trace-free curvature of its
		Hermitian--Einstein connection, as in \eqref{sl:energy}.
	\end{mainthm}
	
	Theorem~\ref{sl:marked} gives $J(P)\ge 2d\lambda/n$. The canonical
	slope inequality and the Hodge index theorem yield a second bound.
	
	\begin{corollary}\label{sl:hodge-marked}
		Put $T=mK_f-(2g-2)P$. Then
		\begin{equation}\label{sl:marked-strong}
			J(P)-\frac{d^2}{gn}\lambda
			=\frac{d^2}{4g(g-1)n}\bigl(gK_f^2-4(g-1)\lambda\bigr)
			-\frac{T^2}{4(g-1)n}\ge0 .
		\end{equation}
		Equality holds precisely when $gK_f^2=4(g-1)\lambda$ and $T$ is
		numerically proportional to $F$.
	\end{corollary}
	
	\begin{introremark}
		Since $d^2/(gn)-2d/n=d(m-2)/(gn)$, we have $J(P)>2d\lambda/n$
		if $m>2$ and $\lambda>0$. For two sections of weight one both bounds
		give $K_f^2+\psi_1+\psi_2\ge4g\lambda/(g+1)$.
		
		In the equality case of Corollary~\ref{join:disk}, substituting
		$2\lambda=r(d_\Sigma-\deg R)$ gives
		\[
		J(P)\ge\frac{d^2r}{2gn}(d_\Sigma-\deg R)
		\ge\frac{dr}{n}(d_\Sigma-\deg R).
		\]
		Equality on the left is characterized in Corollary~\ref{sl:hodge-marked}.
		Theorem~\ref{sl:marked} expresses $nJ(P)-dr(d_\Sigma-\deg R)$ in
		terms of the evaluation kernel and the base locus.
	\end{introremark}
	
	\section{The period map and the Arakelov defect}\label{hg:metric}
	
	The $p_j$ in Theorem~\ref{hg:main} are intrinsic since a change of
	coordinate rescales $d\Phi(\partial_z)$ and the isotropy group acts
	by unitary congruence.
	
	\begin{lemma}\label{hg:spectrum}
		On $U'$ one has
		\[
		K_\Phi\le H_\Phi=-\sum_{j=1}^r p_j^2\le-\frac1r .
		\]
		Equality on the left holds exactly where the second fundamental form
		vanishes. Equality on the right holds exactly where
		$\sigma_1=\cdots=\sigma_r>0$.
	\end{lemma}
	\begin{proof}
		The Gauss equation gives the first assertion. Unitary congruence
		diagonalizes $d\Phi(\partial_z)$. The diagonal polydisk is a totally
		geodesic product of disks of curvature $-1$, so the product curvature
		formula gives $H_\Phi=-\sum_j p_j^2$. Apply Cauchy--Schwarz to
		$\sum_j p_j=1$.
	\end{proof}
	
	\begin{lemma}\label{hg:degrees}
		The degrees of $E$ and $\Omega(-R)$ are given by
		\begin{equation}\label{hg:degree}
			\lambda=\frac1{4\pi}\int_U\omega_\Phi,\qquad
			d_A-\deg R=\frac1{2\pi}\int_{U'}(-K_\Phi)\,\omega_\Phi .
		\end{equation}
	\end{lemma}
	\begin{proof}
		In a period frame the squared Hodge norm on $\det E$ is a constant
		multiple of $\det\operatorname{Im}\tau$. Hence
		\[
		c_1(E,h_{\rm Hdg})=
		-\frac{\sqrt{-1}}{2\pi}\partial\bar\partial
		\log\det\operatorname{Im}\tau=\frac{\omega_\Phi}{4\pi}.
		\]
		This form represents $c_1(E)$ on $B$ by Schmid's theorem~\cite[p.~475]{GGK}.
		
		Dividing the entries of $\theta$ by their common local factor
		identifies $\Omega^\vee(R)$ with a line subbundle of
		$\operatorname{Sym}^2 E^\vee$. Its Hodge metric agrees up to scale
		with the period metric on $U'$ and is smooth across interior zeros.
		For a local frame $v$ of this subbundle, set $w=\log\|v\|^2$. Then
		\[
		c_1(\Omega(-R),h_{\rm Hdg}^\vee)=
		\frac{\sqrt{-1}}{2\pi}\partial\bar\partial w
		=-\frac{K_\Phi}{2\pi}\,\omega_\Phi\quad\text{on }U'.
		\]
		
		At a puncture put $y=1+\log(1/|z|)$. Since the coordinates of
		$v$ have no common zero, there is a local holomorphic covector
		$\ell$ with $\ell(v)=1$. The change from flat to canonical frames
		is polynomial in $\log z$. Schmid's estimates for the Hodge norm
		and its dual~\cite[Theorem~6.6$'$]{Schmid} therefore give
		\[
		C^{-1}y^{-M}\le\|\ell\|^{-1}\le\|v\|\le Cy^M .
		\]
		Thus $|w|=O(\log y)$.
		By Lemma~\ref{hg:spectrum}, $w+\epsilon\log|z|^2$ extends
		subharmonically for each $\epsilon>0$. Its $L^1_{\rm loc}$ limit
		as $\epsilon\downarrow0$ has zero Lelong number by the growth bound.
		Thus the integral equals $\deg\Omega(-R)$.
		
		For $\Omega$ itself, the local weight at $p$ gains the term
		$(\operatorname{ord}_pR)\log|z|^2$, so the curvature measure assigns
		mass $\operatorname{ord}_pR$ to $p$.
	\end{proof}
	
	\begin{proof}[Proof of Theorem~\ref{hg:main}]
		The first identity in \eqref{hg:identity} follows from
		\eqref{hg:degree}, and the second from Lemma~\ref{hg:spectrum} and
		$\sum_{j<k}(p_j-p_k)^2=r\sum_jp_j^2-1$.
		
		If $D_H=0$, both nonnegative summands vanish pointwise on $U'$
		by continuity. Thus the image is locally totally geodesic.
		By Lemma~\ref{hg:spectrum}, a real symplectic transformation takes
		a regular image point to $\sqrt{-1}\,I_g$ and its tangent line to
		$\mathbb C\operatorname{diag}(I_r,0)$. The exponential map identifies
		the image germ with the diagonal disk germ. In the bounded realization,
		the linear equations defining the disk hold on the entire image by
		the identity theorem. Conversely, the disk carries $r$ times the
		Poincar\'e metric, so $K_\Phi=-1/r$ on $U'$.
	\end{proof}
	
	\Needspace{6\baselineskip}
	\begin{corollary}\label{hg:full}
		If $2\lambda=r d_A$, the map $h$ in Theorem~\ref{hg:main} is a
		biholomorphism.
	\end{corollary}
	\begin{proof}
		Theorem~\ref{hg:main} gives $R=0$ and $D_H=0$, and
		\eqref{hg:degree} gives $d_A>0$. For the complete Poincar\'e form
		$\omega_{\rm P}$ on $U$, the Ahlfors--Schwarz lemma~\cite{Ahlfors}
		gives $\omega_\Phi\le r\omega_{\rm P}$. Both forms have area
		$2\pi r d_A$ by \eqref{hg:degree} and Gauss--Bonnet, so they agree.
		Thus $h$ is a local isometry from the complete universal cover of
		$U$ to the simply connected disk $\mathbb H_1$, hence an isomorphism.
	\end{proof}
	
	We compare \eqref{hg:identity} with the determinant formula of
	Green, Griffiths and Kerr~\cite[(VI.A.4)--(VI.A.5), (VI.A.10)]{GGK}.
	Put $\mathcal K=\ker\theta$. The quotient $Q=E/\mathcal K$ is
	torsion-free, hence locally free on $B$. By symmetry,
	dividing out $R$ induces an injection
	\[
	\theta_0:Q\longrightarrow Q^\vee\otimes\Omega(-R),\qquad
	Z_\theta=\operatorname{div}(\det\theta_0).
	\]
	The logarithmic determinant divisor is $rR+Z_\theta$.
	Since $\det\theta_0$ is a section of
	$(\det Q)^{-2}\otimes\Omega(-R)^{\otimes r}$, we have
	$\deg Z_\theta=r(d_A-\deg R)-2(\lambda-\deg\mathcal K)$.
	Thus the curvature integral in \eqref{hg:identity} satisfies
	\begin{equation}\label{hg:algebra}
		D_H=\deg Z_\theta-2\deg\mathcal K,\qquad \deg\mathcal K\le0 .
	\end{equation}
	If $D_H<2$, integrality gives $\deg\mathcal K=0$. Then $\mathcal K$
	is flat~\cite[pp.~510--511]{GGK} and, together with its conjugate,
	defines a real unitary summand. If $D_H=0$, then also $Z_\theta=0$,
	so $\theta_0$ is an isomorphism. Moreover,
	$gd_A-2\lambda=(g-r)d_A+r\deg R+D_H$, so
	$gd_A-2\lambda<d_A$ forces $r=g$.
	
	For $p\in A$ let $t_p$ be the rank of the logarithm of local
	monodromy. In a semiabelian degeneration $t_p$ is the toric rank.
	The residue of $\theta$ has rank $t_p\le r$
	\cite[(VI.A.7)--(VI.A.11)]{GGK}. Indeed, the limiting $F^1$ maps
	onto $\operatorname{Gr}^W_2$ of type $(1,1)$ and meets $W_0$ of
	type $(0,0)$ trivially. If $t_p>0$, the common factor is a unit at
	$p$ and $\theta_0(p)$ has rank $t_p$. In Smith normal form $r-t_p$
	entries on the diagonal are divisible by a local parameter, so
	$\operatorname{ord}_p Z_\theta\ge r-t_p$. Consequently
	\begin{equation}\label{hg:bound}
		2\lambda\le r(d_A-\deg R)+2\deg\mathcal K
		-\sum_{\substack{p\in A\\t_p>0}}(r-t_p).
	\end{equation}
	If $t_p>0$ for all $p\in A$, the right side is
	$r(2g(B)-2-\deg R)+2\deg\mathcal K+\sum_{p\in A}t_p$.
	
	\begin{proof}[Proof of Corollary~\ref{join:disk}]
		By Torelli the period map is nonconstant. Apply Theorem~\ref{hg:main}
		with $A=\Sigma$. For $p\in\Sigma$, the normalization sequence of
		the stable fibre identifies the toric rank $t_p$ with the first
		Betti number of its dual graph. This graph has a cycle, so $t_p>0$.
		If $D_H=0$, then \eqref{hg:bound} gives
		\[
		0\ge -2\deg\mathcal K+\sum_{p\in\Sigma}(r-t_p)\ge0 .
		\]
		Thus $t_p=r$ for every $p\in\Sigma$.
	\end{proof}
	
	\begin{remark}\label{hg:pullback}
		Let $\pi:B'\to B$ be a finite cover of degree $s$, let
		$A'=(\pi^{-1}A)_{\rm red}$, and denote by $J_\pi$ the ramification
		divisor over $U$. For $z=w^e$, the differential $\pi^*dz$ vanishes
		to order $e-1$, whereas $\pi^*(dz/z)=e\,dw/w$. Hence
		\[
		d_{A'}=s d_A+\deg J_\pi,\qquad R'=\pi^*R+J_\pi .
		\]
		The Hodge bundle and the induced form $\theta_0$ pull back. Thus
		$\lambda'=s\lambda$, $\mathcal K'=\pi^*\mathcal K$,
		$Z'_\theta=\pi^*Z_\theta$ and $D'_H=sD_H$.
		
		Branching over a regular point of a uniformizing map gives a ramified
		map $h$ with $D'_H=0$. Removing a regular point instead increases
		both $d_A$ and $\deg R$ by one, since $dz=z\,dz/z$. The resulting
		map omits the orbit of that point.
	\end{remark}
	
	\Needspace{13\baselineskip}
	\section{Evaluation of differentials and the slope defect}\label{sl:linear}
	
	Let $V$ be a vector bundle of rank $n\ge2$ on $B$ and $L$ a line
	bundle of fibre degree $d$ on $X$. A map $f^*V\to L$ surjective
	along a general fibre $F$ gives an exact sequence
	\[
	0\longrightarrow N\longrightarrow f^*V
	\longrightarrow\mathcal I_Z L(-D)\longrightarrow0 .
	\]
	The divisor $D$ is effective and vertical, $Z$ is finite, and $N$
	is locally free by the depth lemma. The calculation of Barja and
	Stoppino~\cite[proof of Proposition~2.4, pp.~24--25]{BS} for
	$V\subseteq f_*L$ uses only this sequence and gives
	\begin{equation}\label{sl:ev-eq}
		nL^2-2d\deg V=\Delta(N)+2(n-1)\ell(Z)+n(2L\cdot D-D^2).
	\end{equation}
	
	If $N|_F$ is semistable, Moriwaki's relative Bogomolov inequality
	\cite[Theorem~2.2.1]{Moriwaki96} gives $\Delta(N)\ge0$.
	If $L$ is relatively nef, then $L\cdot D\ge0$ and $D^2\le0$.
	Equality $D^2=0$ forces $D$ to be a sum of fibres. Thus for $d>0$,
	$2L\cdot D-D^2$ vanishes exactly when $D=0$.
	
	\begin{lemma}\label{sl:marked-degree}
		For $L=\omega_{X/B}(P)$ one has
		\[
		\deg f_*L=\lambda-\frac12\sum_i a_i(a_i-1)\psi_i,\qquad
		L^2=K_f^2+\sum_i(2a_i-a_i^2)\psi_i .
		\]
	\end{lemma}
	\begin{proof}
		Each fibre $Y$ is connected and reduced and meets $P$, so
		$H^0(Y,\mathcal O_Y(-P|_Y))=0$. Duality and base change give
		$R^1f_*L=0$ and $\operatorname{rk}f_*L=n$.
		Since $R^1f_*\omega_{X/B}=\mathcal O_B$, Riemann--Roch gives
		\[
		2(\deg f_*L-\lambda)=K_f\cdot P+P^2 .
		\]
		Now use $K_f\cdot P_i=-P_i^2=\psi_i$ and $P_i\cdot P_j=0$ for $i\ne j$.
	\end{proof}
	
	\begin{lemma}\label{sl:energy-lemma}
		Let $W$ be a vector bundle of rank $q$ on $X$ with $W|_F$ stable.
		For any ample divisor $H$, the bundle $W$ is stable with respect to
		$H+tF$ for all sufficiently large integers $t$. The trace-free
		curvature $F_W^0$ of its Hermitian--Einstein connection satisfies
		\begin{equation}\label{sl:energy}
			\Delta(W)=\frac{q}{4\pi^2}\|F_W^0\|_{L^2}^2 .
		\end{equation}
	\end{lemma}
	\begin{proof}
		Apply Halic~\cite[Theorem~1.6(ii)]{Halic} with a polarization of
		degree one on $B$.
		For a K\"ahler form in $H+tF$, Donaldson's theorem~\cite{Donaldson}
		gives a Hermitian--Einstein connection. Its trace-free curvature is
		a primitive $(1,1)$-form, hence anti-self-dual. Chern--Weil theory
		gives \eqref{sl:energy} with the Riemannian norm on two-forms and
		the pairing $-\operatorname{tr}(UV)$ on skew-Hermitian endomorphisms.
	\end{proof}
	
	\begin{proof}[Proof of Theorem~\ref{sl:marked}]
		Take $L=\omega_{X/B}(P)$ and $V=f_*L$. Since $d-n=g-1$,
		Lemma~\ref{sl:marked-degree} gives
		\[
		nL^2-2d\deg f_*L=nJ(P)-2d\lambda .
		\]
		Since $d\ge2g$, the complete linear series of $L|_F$ is base-point-free
		and its evaluation kernel is semistable~\cite{Butler}.
		Both $K_f$ and $P$ are relatively nef, so \eqref{sl:ev-eq} gives
		\eqref{sl:weights}. The two base locus terms vanish precisely when
		$D=0$ and $Z=\varnothing$, that is, when evaluation is surjective.
		
		If $m>2$, then $d>2g$ and Butler's theorem gives stability of
		$N|_F$. Apply Lemma~\ref{sl:energy-lemma} with $q=n-1$.
	\end{proof}
	
	For canonical evaluation let $N_c,D_c,Z_c$ denote the kernel,
	fixed divisor and residual base scheme. Then \eqref{sl:ev-eq} gives
	\begin{equation}\label{sl:canon}
		gK_f^2-4(g-1)\lambda
		=\Delta(N_c)+2(g-1)\ell(Z_c)+g(2K_f\cdot D_c-D_c^2).
	\end{equation}
	The restriction $N_c|_F$ is semistable~\cite{PR}, so all three
	terms are nonnegative~\cite[Example~2.4]{BS}.
	For nonhyperelliptic $F$ the restriction is stable and
	\eqref{sl:energy} applies. For $g=2$, $N_c$ has rank one and
	$\Delta(N_c)=0$.
	
	\begin{proof}[Proof of Corollary~\ref{sl:hodge-marked}]
		Expanding $T^2$ and using $d^2-m^2=4(g-1)n$ gives
		\[
		d^2 K_f^2-T^2=4(g-1)n J(P).
		\]
		Subtract $4(g-1)d^2\lambda/g$ and use \eqref{sl:canon}.
		Since $T\cdot F=F^2=0$, the Hodge index theorem gives $T^2\le0$,
		with equality precisely when $T$ is numerically proportional to $F$.
	\end{proof}
	
	\begin{remark}
		For a smooth family, Hain's formula~\cite[Theorem~11.5]{Hain}
		with weights $(2g-2)a_i$ identifies $-T^2/2$ with the degree of
		the polarization class pulled back by the section $[-T]$ of the
		relative Jacobian. This class vanishes on the zero section.
	\end{remark}
	
	Suppose $f$ is nonisotrivial and take $A=\Sigma$.
	On the stable model, let $\delta_0$ count nonseparating nodes and
	$\delta_i$ count nodes separating genera $i$ and $g-i$ for
	$1\le i\le\lfloor g/2\rfloor$. Count a node $xy=t^e$ with
	multiplicity $e$. Moriwaki's inequality~\cite[Theorem~D]{Moriwaki}
	gives
	\[
	D_M:=gK_f^2-4(g-1)\lambda
	-\sum_{i>0}\bigl(4i(g-i)-g\bigr)\delta_i\ge0 .
	\]
	
	\begin{corollary}\label{join:prop}
		For the period map of the Jacobians, $D_H$ and $D_M$ satisfy
		\begin{equation}\label{join:identity}
			(4g+2)r(d_\Sigma-\deg R)
			=(4g+2)D_H+D_M+g\delta_0+\sum_{i>0}4i(g-i)\delta_i .
		\end{equation}
	\end{corollary}
	\begin{proof}
		The relative Noether formula $12\lambda=K_f^2+\sum_i\delta_i$ gives
		\[
		D_M=(8g+4)\lambda-g\delta_0-\sum_{i>0}4i(g-i)\delta_i .
		\]
		Substitute $2\lambda=r(d_\Sigma-\deg R)-D_H$.
	\end{proof}
	
	If the stable model is regular with one node in each singular fibre,
	$D_M$ is the discriminant of Moriwaki's modification of $N_c$ at the
	separating nodes~\cite[Claims~3.5--3.8]{Moriwaki96}.
	The modification restricts to $N_c|_F$, so \eqref{sl:energy}
	also applies to it for nonhyperelliptic $F$.
	
	\begin{example}\label{join:lu}
		For the family in Lu and Zuo~\cite[Example~8.2]{LuZuo}, $g=4$,
		$g(B)=2$, $\Sigma=\varnothing$ and $\lambda=4$.
		Since $2\lambda=g d_\Sigma$, Theorem~\ref{hg:main} gives $r=4$,
		$R=0$ and $D_H=0$. Each of the six singular fibres has two nodes
		of type $1$ and multiplicity one. Thus $\delta_1=12$, all other
		$\delta_i$ vanish, and \eqref{join:identity} gives
		$D_M=18\cdot4\cdot2-12\cdot12=0$.
	\end{example}
	
	\section*{Funding}
	Kefeng Liu is partially supported by the National Key Research and
	Development Program of China (grant~2024YFA1013201), the Natural Science
	Foundation of Chongqing (grant~CSTB2024NSCQ-LZX0040), and the Special
	Project of Chongqing Municipal Science and Technology Bureau
	(grant~2025CCZ015).
	
	Liangdi Zhang is supported by the National Natural Science Foundation
	of China (grant~12601080), the General Program of the Natural Science
	Foundation of Chongqing (grant~CSTB2026NSCQ-GPX1340), the Scientific
	Research Foundation of Chongqing University of Technology
	(grant~2026ZDZ012), the Youth Project of the Science and Technology
	Research Program of Chongqing Education Commission of China
	(grant~KJQN202601108), and the Chongqing Natural Science Foundation
	Innovation and Development Joint Fund (grant~CSTB2025NSCQ-LZX0059).
	
	\section*{Declaration of AI use}
	The authors used ChatGPT for preliminary proof development, numerical
	experiments, and proofreading, and OpenAI Codex to revise the exposition,
	cross-references, and typesetting. The authors take full responsibility
	for the content of this article.

\end{document}